\documentclass[11pt,a4paper,leqno]{amsart}
\usepackage[T1]{fontenc}
\usepackage{lmodern,amssymb}
\usepackage[expansion=false]{microtype}
\usepackage[a4paper,textwidth=151mm,textheight=237mm,centering,footskip=11mm]{geometry}
\usepackage[hidelinks,pdfencoding=auto,pdfauthor={Shisong Xu},
  pdftitle={A conjecture of Erdős on products of terms in arithmetic progression}]{hyperref}

\newcommand{\Q}{\mathbb Q}
\newcommand{\Z}{\mathbb Z}
\newcommand{\F}{\mathbb F}
\newcommand{\eps}{\varepsilon}
\newcommand{\arxiv}[1]{\href{https://arxiv.org/abs/#1}{\mbox{arXiv:#1}}}
\newtheoremstyle{result}{7pt plus 2pt minus 1pt}{6pt plus 2pt minus 1pt}
  {\itshape}{}{\bfseries}{.}{.6em}{}
\theoremstyle{result}
\newtheorem{theorem}{Theorem}[section]
\newtheorem{lem}[theorem]{Lemma}
\newtheorem{prop}[theorem]{Proposition}
\newtheorem{conj}[theorem]{Conjecture}
\numberwithin{equation}{section}
\makeatletter
\def\@settitle{\begingroup\centering\Large\bfseries\@title\par\endgroup}
\def\@setauthors{\nobreak\vskip 8pt\begingroup\centering\large\authors\par\endgroup}
\renewcommand{\section}{\@startsection{section}{1}{\z@}%
  {17pt plus 5pt minus 3pt}{8pt plus 2pt minus 2pt}{\normalfont\large\bfseries\centering}}
\makeatother

\title[Products of terms in arithmetic progression]{A conjecture of Erd\H{o}s on products of terms\\ in arithmetic progression}
\author{Shisong Xu}
\address{\upshape School of Mathematics, Nanjing University, Hankou Road 22, Nanjing, People's Republic of China}
\email{\href{mailto:shsxu@smail.nju.edu.cn}{shsxu@smail.nju.edu.cn}}

\begin{document}
\begin{abstract}
We prove a conjecture of Erd\H{o}s that the product of sufficiently many
consecutive terms of a primitive arithmetic progression of positive
integers is never a perfect power. If negative terms are allowed, exactly
two families of squares occur at these lengths. More generally,
fix $A>0$ and omit at most $Ak/\log k$ terms from a primitive progression of
length $k$. If the remaining product is a nonzero perfect power times
a $k$-smooth integer, then every remaining term is $k$-smooth once $k$
exceeds an effectively computable bound depending only on $A$.
The proof combines level lowering with an inverse sieve for lines.
\end{abstract}
\maketitle
\vspace{-13pt}

\section{Introduction}

Erd\H{o}s and Selfridge \cite{ES} proved that a product of two or more
consecutive positive integers cannot be a perfect power. For an
arithmetic progression of length $k$ a coprimality condition is
essential. If the product is $P$, multiplying each term by $P$ gives a
progression with product $P^{k+1}$. Erd\H{o}s conjectured that for
sufficiently large $k$ coprimality alone rules out perfect powers
when all terms are positive \cite{BS20}. We prove this
conjecture and classify the solutions when both signs are allowed.

Let $k,h\ge2$ be integers. Throughout the paper we write
\[
 N_i=n+id\quad (0\le i<k),\qquad
 n\in\Z,\quad d\in\Z_{>0},\quad \gcd(n,d)=1.
\]
We call such a progression primitive.

\begin{theorem}\label{integer}
There is an effectively computable absolute constant $k_0$ such that
for $k\ge k_0$ the equation
\begin{equation}\label{exact}
             \prod_{i=0}^{k-1} N_i=y^h,\qquad y\in\Z\setminus\{0\},
\end{equation}
is soluble if and only if $h=d=2$ and one of the following holds.
\begin{enumerate}
\item[\textup{(i)}] $4\mid k$ and $n=1-k$.
\item[\textup{(ii)}] $k$ is an odd square and $n=2-k$.
\end{enumerate}
\end{theorem}

In case \textup{(i)} the terms occur in opposite pairs. In
case \textup{(ii)} all but the last term pair off, and the last
term is the square $k$.

The difficulty in \eqref{exact} is to treat all exponents with the
same lower bound on $k$. Bennett and Siksek \cite{BS20}
proved that any prime exponent in a solution for large $k$ satisfies
$h\le\exp(10^k)$. At the other end of the range, Pratt
\cite{P2} obtained the classification in
Theorem~\ref{integer} for $2\le h\le(\log\log k)^{1/5}$. Our proof covers the intervening range
\[
                    (\log\log k)^{1/5}<h\le\exp(10^k)
\]
for prime exponents and gives the classification for all exponents
with a single effective threshold. This settles Pratt's conjecture
\cite[Conjecture~1.1]{P2} for sufficiently large $k$.

There is a corresponding statement for the Erd\H{o}s--Selfridge curves
\begin{equation}\label{curve}
          y^h=\prod_{i=0}^{k-1}(x+i),\qquad x,y\in\Q,\quad y\ne0 .
\end{equation}
For sufficiently large $k$ the only solutions have $h=2$, $4\mid k$ and
\begin{equation}\label{family}
       x=-\frac{k-1}{2},\qquad
       y=\pm 2^{-k/2}\prod_{j=1}^{k/2}(2j-1).
\end{equation}
This proves Sander's conjecture \cite{Sand} for large $k$ in the
form corrected in \cite[Conjecture~A and Remark~1.1]{P1}.
Bennett and Siksek \cite[Theorem~1]{BS16} bounded the prime exponent
in \eqref{curve} in terms of $k$, and Das and Pratt
\cite[Theorem~1.3]{DP} improved that bound for large $k$.
Pratt \cite[Theorem~1.2]{P1} excluded nontrivial points for large $k$
and primes $5\le h\le(\log\log k)^{1/5}$ with $h\nmid k$.
Combining the classification for large $k$ with \cite[Theorem~1]{BS16}, we see that
only finitely many quadruples
$(k,h,x,y)$ remain outside \eqref{family} and the conic
$(k,h)=(2,2)$, even as $k$ varies.

The proof of Theorem~\ref{integer} rests on a stronger assertion
about primes exceeding $k$. Call a nonzero integer \emph{$k$-smooth}
if all its prime factors are at most $k$. For a set of retained indices
$S\subseteq\{0,\ldots,k-1\}$ put
\[
            m=k-|S|,\qquad M=\max\{|n|,|n+(k-1)d|\}.
\]
We allow a $k$-smooth multiplier $b$ of either sign and consider
\begin{equation}\label{prod}
              \prod_{i\in S} N_i=b y^h\ne0,\qquad b,y\in\Z .
\end{equation}

\begin{theorem}\label{smooth}
For every $A>0$ there is an effectively computable $k_0(A)$ such that
if $k\ge k_0(A)$, $m\le Ak/\log k$ and \eqref{prod} holds with $b$
$k$-smooth, then $N_i$ is $k$-smooth for every $i\in S$. Moreover,
$M\ll_A k$ and $d\ll_A 1$.
\end{theorem}

Pratt \cite[Theorem~1.5]{P2} proved smoothness for $A=0.2$ and
$2\le h\le(\log\log k)^{1/5}$. Theorem~\ref{smooth} allows any fixed
$A$ and all $h$ simultaneously. For $m=0$ it gives the list in
\cite[Conjecture~1.3]{P2} for large $k$, extending
\cite[Theorem~1.4]{P2}. For $d\ge3$ the least possible number of
omissions in \eqref{prod} is asymptotic to $k/(2\log k)$, uniformly in $h$.

Suppose a prime greater than $k$ divides a retained term.
It divides no other term. For any prime $p\mid h$ we can therefore write the retained
terms as signed smooth factors times $p$th powers, as in
\cite{P1,P2}. Section~\ref{sec:basic} produces $\gg_A k$ disjoint
groups of six terms. In each group the smooth parts and the index
differences are bounded multiples of one integer $f$. For bounded
$p$ the groups yield distinct rational points on the same curve
\eqref{sixcurve} of genus $2p-2$.

For large $p$ we associate to each group the pair $(f,i)$,
where $i$ is its first index. We attach Frey curves to the groups as in
\cite[\S3]{BS20}. Level lowering
restricts the pairs modulo many primes to lines through $(0,-n/d)$
(Proposition~\ref{covers}). The key step is to recover a single
rational line containing a positive proportion of the pairs.
In Proposition~\ref{line} we apply the larger sieve twice, first
to identify a common intercept and then to count the possible slopes.
In Section~\ref{sec:end} the congruences for the intercept yield
three distinct $p$th powers in arithmetic progression, contradicting
Darmon and Merel \cite{DM}. The finite calculations in
the appendix concern only short progressions.

\clearpage
\section{The smooth parts of the terms}\label{sec:basic}

Fix $A>0$ and assume \eqref{prod} with $b$ $k$-smooth and
$m\le Ak/\log k$. We argue by contradiction, assuming that a prime
greater than $k$ divides a retained term. All implied constants and
lower bounds on $k$ in the proof are effective. Unless otherwise
indicated, they may depend only on $A$.

Fix a prime $p\mid h$. Since $\gcd(N_i,N_j)\mid i-j$ for $i\ne j$,
the valuation of each $N_i$ at every prime exceeding $k$ is a multiple
of $p$ for $i\in S$. Write
\begin{equation}\label{ai}
 N_i=\eps_i a_i x_i^p,\qquad
 \eps_i=\operatorname{sgn}(N_i),\qquad
 a_i=\prod_{q\le k}q^{v_q(N_i)},\qquad x_i\in\Z_{>0}.
\end{equation}
In sums and products indexed by $q$ or $r$, these letters denote
primes. For Mertens' estimates and the elementary bounds on $\pi(x)$
and $\sum_{q\le x}\log q$ we use Rosser and Schoenfeld \cite{RS}.
The $x_i$ are pairwise coprime and each is either $1$ or greater
than $k$. Our assumption gives
\begin{equation}\label{height}
                              M>k^p .
\end{equation}

\begin{lem}\label{log}
There is a subset $S_0\subseteq S$ with $|S\setminus S_0|\le\pi(k)$
such that
\begin{equation}\label{factorial}
 \prod_{i\in S_0}a_i\ \bigg|\
 (k-1)!\prod_{q\mid d} q^{-v_q((k-1)!)} .
\end{equation}
Moreover,
\begin{equation}\label{dcost}
 \sum_{i\in S_0}\left|\log\frac{a_i}{k}\right|+k\Omega\ll_A k,
 \qquad \Omega=\sum_{\substack{q\le k\\ q\mid d}}\frac{\log q}{q}.
\end{equation}
\end{lem}

\begin{proof}
For each prime $q\le k$ dividing some $N_i$ with $i\in S$, discard
one index at which $v_q(N_i)$ is maximal. Let $S_0$ be the complement
in $S$ of the union of these indices. For each $e\ge1$ the indices
with $q^e\mid N_i$ lie in one class modulo $q^e$, and at least one
was discarded if any occurred. At most $\lfloor(k-1)/q^e\rfloor$
remain. This proves \eqref{factorial}, since primes dividing $d$
occur nowhere. In particular,
\begin{align*}
 \sum_{i\in S_0}\log a_i
 &\le k\log k-\sum_{\substack{q\le k\\q\mid d}}
               \left\lfloor\frac{k-1}{q}\right\rfloor\log q\\
 &\le k\log k-k\Omega+O(k).
\end{align*}
As $k-|S_0|\le m+\pi(k)\ll_A k/\log k$, it remains to bound the
sum of $\log(k/a_i)$ over $a_i<k$.

Fix a value $a\le k$ of $a_i$ and put $L=\lceil k/a\rceil$.
Since $\gcd(a,d)=1$, all such indices are congruent modulo $a$. On this residue class
$N_i/a$ runs through a progression of at most $L$ integers of
difference $d$. We claim that, with an absolute constant,
\begin{equation}\label{mult}
              |\{i\in S:a_i=a\}|\ll L/\log^4(2L).
\end{equation}
If $p$ is odd, three equally spaced occurrences would give three
distinct nonzero $p$th powers in arithmetic progression with
coprime roots. This contradicts Darmon and Merel
\cite[Main Theorem, part~1]{DM}. Bennett and Siksek \cite[\S9]{BS20} used Roth's theorem to
find triples of indices. Here \eqref{mult} follows from the
quantitative estimate of Kelley and Meka \cite{KM} in the form given by Bloom and Sisask
\cite[Theorem~1]{Blo}.

For $p=2$ we count squares in a progression $a'+jd$ and in its
negative. A stronger estimate is due to Bombieri, Granville and
Pintz \cite{BGP}. For the effective bound needed here, recall that
if $G\in\Z[X,Y]$ has degree $D$ and coefficients bounded in absolute
value by $B\ge3$, then
\begin{equation}\label{remond}
 \big|\{(X,Y)\in\Q^2:G(X,Y)=0\}\big|\le B^{\,2^{3^{D^2}}}
\end{equation}
whenever this set is finite, by R\'emond \cite[Th\'eor\`eme~1]{Rem}.

Partition the positions into consecutive blocks of length
$w=\lceil\log^4(2L)\rceil$, allowing a shorter last block.
Six squares at distinct offsets $h_1,\ldots,h_6$ in a block
starting at $s$ give a rational point on
\[
           Y^2=\prod_{\nu=1}^6(X+h_\nu),\qquad X=a'/d+s,
\]
since the product of the squares is divided by $d^6$. The curve has
genus two, hence finitely many rational points by Faltings \cite{Fal}.
Its coefficients are bounded by $(1+w)^6$, and distinct blocks give
distinct $X$. By \eqref{remond}, even after summing over at most $w^6$
choices of offsets, the blocks containing six or more squares contribute
$O((1+w)^C)$ positions for an effective absolute $C$. The other blocks
contribute at most $5\lceil L/w\rceil$ squares, proving \eqref{mult}.

For $2^j\le k/a<2^{j+1}$ there are at most $k/2^j$ values of $a$,
each occurring $O(2^j/(1+j)^4)$ times. Thus
\[
     \sum_{\substack{i\in S\\a_i<k}}\log(k/a_i)
         \ll k\sum_{j\ge0}(1+j)^{-3}\ll k ,
\]
as required.
\end{proof}

We next find common divisors of size comparable to $k$. Dividing the $a_i$ by suitable primes in a fixed interval forces
the quotients to take far fewer values than there are indices.

\begin{lem}\label{groups}
There are integers $0=s_0<s_1<\cdots<s_5$ and nonzero integers
$\beta_0,\ldots,\beta_5$, all bounded in terms of $A$, and a set
$\mathcal P$ of $\gg_A k$ distinct pairs $(f,i)$ with $1\le f\le k$
and $f\asymp_A k$ such that
\begin{equation}\label{groupset}
 i_j=i+s_j f\in S,\qquad
 N_{i_j}=f\beta_j x_{i_j}^{p},\qquad x_{i_j}>k
 \quad(0\le j\le5).
\end{equation}
The sets of six indices are pairwise disjoint. Each $f$ occurs in
$O_A(1)$ pairs.
\end{lem}

\begin{proof}
By \eqref{dcost} we can fix an integer $H_*$ so that at least $11k/12$
indices in $S_0$ satisfy $k/H_*\le a_i\le H_* k$. If $x_i=1$ at any
such index, then $|N_i|\le H_* k$ and \eqref{height} gives
$d\ge(M-H_*k)/(k-1)\ge k/2$. Thus there are at most $4H_*+1$ such
indices with $x_i=1$. At least $9k/10$ indices therefore satisfy
$k/H_*\le a_i\le H_*k$ and $x_i>k$.

Fix a large integer $T$ with $\sqrt T\ge100H_*$ and put
\[
 \mathcal R=\{r\text{ prime}:\sqrt T<r\le T,\ r\nmid d\},\qquad
 \sigma=\sum_{r\in\mathcal R}1/r .
\]
For $k\ge T$, the primes excluded by $r\mid d$ cost at most
$2\Omega/\log T$. Mertens' theorem therefore gives
$\sigma=\log 2+o_{T\to\infty}(1)$ uniformly in $d$ subject to
\eqref{dcost}. For $r\in\mathcal R$, the condition $r\mid N_i$
selects one class modulo $r$, and the analogous statement holds for
the product of two distinct such primes. By inclusion and exclusion
at least
\[
                k(\sigma-\sigma^2/2)-O(T^2)>k/3
\]
positions have a divisor in $\mathcal R$, first taking $T$ and then
$k$ sufficiently large.

At least $k/5$ of these positions satisfy the preceding size conditions.
Choose a divisor $r_i\in\mathcal R$ of $N_i$ at each of them. Then
\[
                k/(H_*T)\le f_i=a_i/r_i\le k/100 .
\]
Group equal values $f_i=f$ in sixes, discarding at most five indices
per value. This leaves at least $(k/5-5k/100)/6=k/40$ groups.
Since $\gcd(f,d)=1$, the indices of a group are congruent modulo $f$.
In increasing order they are $i+s_j f$ with $0\le s_j\le H_*T$,
and $\beta_j=\eps_{i_j}r_{i_j}$ in \eqref{groupset}.

There are at most $J_*=(1+H_*T)^5(2T)^6$ choices for the shifts and
coefficients. One choice occurs in at least $k/(40J_*)$ groups.
For each $f$ the initial indices lie in one class modulo $f$, giving
at most $1+H_*T$ choices of $i$.
\end{proof}

For each $(f,i)\in\mathcal P$ put
\[
 U=\frac{N_i}{fd},\qquad
 V=\frac{x_{i_0}x_{i_1}x_{i_2}}{x_{i_3}x_{i_4}x_{i_5}} .
\]
Taking the quotient of the two triple products gives
\begin{equation}\label{sixcurve}
 \frac{\beta_0\beta_1\beta_2}{\beta_3\beta_4\beta_5}\,V^p
       =\frac{(U+s_0)(U+s_1)(U+s_2)}{(U+s_3)(U+s_4)(U+s_5)} .
\end{equation}
The six simple zeros and poles give a geometrically integral cover
of degree $p$, totally ramified at these six points and unramified
elsewhere, including at infinity. By Riemann--Hurwitz its genus is
$1-p+3(p-1)=2p-2\ge2$. The affine curve obtained by clearing
denominators is smooth, since the numerator has simple zeros and
shares no zero with the denominator. Faltings' theorem \cite{Fal}
again gives finiteness.

The denominators of the $V$ in lowest terms are the products
$x_{i_3}x_{i_4}x_{i_5}$. They exceed one and are pairwise coprime
by disjointness. Thus the same curve contains at least $k/(40J_*)$
distinct rational points. Its defining polynomial has degree $p+3$
and coefficients of absolute value at most
$B_*=\max(3,T^3(1+H_*T)^3)$. For any fixed $p_0\ge2$, \eqref{remond}
gives
\begin{equation}\label{smallp}
       p\le p_0\quad\Longrightarrow\quad
       k\le40J_* B_*^{\,2^{3^{(p_0+3)^2}}}.
\end{equation}
It remains to choose $p_0$ in terms of $A$ and to exclude $p>p_0$.

\section{Frey curves and congruences for the indices}\label{sec:trace}

Put $s=s_1$, $t=s_2$ and $\mathcal D=6st(t-s)|\beta_0\beta_1\beta_2|$.
For the rest of this section assume $p>\max(163,\mathcal D)$.
For $(f,i)\in\mathcal P$ set $U_j=N_{i_j}/f=\beta_j x_{i_j}^p$
for $0\le j\le2$. The identities $U_1-U_0=sd$ and $U_2-U_0=td$
give
\[
           L=(t-s)U_0,\qquad R=sU_2,\qquad L+R=tU_1 .
\]
We attach to this triple the Frey curve
\begin{equation}\label{frey}
                 E_{f,i}:\quad Y^2=X(X-L)(X+R).
\end{equation}

\begin{lem}\label{same}
On a subset of $\mathcal P$ of size $\gg_A k$, the curves
\eqref{frey} have good reduction at every prime $q\le k$ with
$q\nmid p\mathcal D$. For each such $q$ their traces $a_q(E_{f,i})$
are congruent to one another modulo $p$.
\end{lem}

\begin{proof}
Discard the one group, if any, for which $p\mid x_{i_0}x_{i_1}x_{i_2}$.
There is at most one by disjointness and coprimality. The invariants
\[
       \Delta=16\big(LR(L+R)\big)^2,\qquad
       c_4=16(L^2+LR+R^2)
\]
give good reduction at $p$ and at the stated primes $q$. A prime
$r\nmid\mathcal D$ dividing $\Delta$ divides exactly one of
$L,R,L+R$. Hence $r\nmid c_4$, the model is minimal at $r$,
the reduction is multiplicative and $p\mid v_r(\Delta)$.

By Mazur's isogeny theorem \cite[Theorem~1]{Mazur}, $E_{f,i}[p]$
is irreducible. Modularity \cite{BCDT} and Ribet's theorem
\cite{Rib}, in the form of \cite[Theorem~3 and Lemma~2.1(i)]{BS20},
remove all primes $r\nmid\mathcal D$ from the level. The conductor
exponents at $2$, at $3$ and at primes greater than $3$ are at most
$8$, $5$ and $2$, respectively \cite[Theorem~6.2]{BK}. Thus the
representation arises from a normalized newform $g$ of weight two
and level dividing
\[
        N_* = 2^8 3^5\prod_{\substack{r\mid\mathcal D\\ r>3}}r^2 .
\]

Fix one representative per Galois orbit, conjugating the prime
ideal $\mathfrak p\mid p$ along with $g$. The number of primes
above $p$ in the coefficient field is at most its degree, which
equals the orbit size. Hence the number of pairs $(g,\mathfrak p)$
is at most $\sum_{N\mid N_*}\dim S_2(\Gamma_0(N))$, effectively
bounded in terms of $A$ \cite[Chapters~3, 5 and 6]{DS}.
One such pair therefore gives
$a_q(E_{f,i})\equiv a_q(g)\pmod{\mathfrak p}$ simultaneously at
all these primes $q$ for $\gg_A k$ pairs $(f,i)$. Since $\mathfrak p\cap\Z=p\Z$, this proves the lemma.
\end{proof}

We need a bound for a trace class that is uniform in both primes.

\begin{lem}\label{trace}
Let $p,q\ge5$ be distinct primes and $u\in\F_p$. The number of
$j$-invariants of elliptic curves over $\F_q$ with $a_q(E)\equiv u\pmod p$
is
\[
                          \ll q(p^{-1}+q^{-1/14})
\]
with an effective absolute constant.
\end{lem}

\begin{proof}
For $p\le q^{1/10}$ the proportion of $\F_q$-isomorphism classes
with the prescribed trace residue is, by Castryck and Hubrechts
\cite[Theorem~1]{CH},
\[
  \frac{p^2+p\bigl(\frac{u^2-4q}{p}\bigr)}{p^3-p}
       +O\!\left(\frac{p^2\log\log p}{\sqrt q}\right)
      \ll p^{-1}+q^{-1/14}.
\]
There are $O(q)$ classes since each $j$ has at most six twists.

For $p>q^{1/10}$ at most $1+4\sqrt q/p$ traces are possible
in the Hasse interval. Apply Lenstra's bound
\cite[Proposition~1.9(a)]{Len} to the corresponding orders $q+1-a_q$.
Each class has weight $1/|\operatorname{Aut}_{\F_q} E|\ge1/6$,
so the number of classes is
\[
 \ll (1+4\sqrt q/p)\sqrt q\,\log q\,(\log\log q)^2
 \ll q^{13/14} .\qedhere
\]
\end{proof}

Keep the subset in Lemma~\ref{same}, still denoted by $\mathcal P$,
and let
\begin{equation}\label{ad}
 \mathcal Q=\{q\le k:q\text{ prime},\ q\nmid pd\mathcal D\},\qquad
 \tau_q=n/d\bmod q\quad(q\in\mathcal Q).
\end{equation}
By \eqref{dcost}, the omitted primes satisfy
\begin{equation}\label{weight}
            \sum_{\substack{q\le k\\ q\notin\mathcal Q}}
                       \frac{\log q}{q}\ll_A 1 .
\end{equation}

\begin{prop}\label{covers}
For each $q\in\mathcal Q$ there is a nonempty
$\Lambda_q\subseteq\F_q$ with
\begin{equation}\label{msize}
                  m_q=|\Lambda_q|\ll q(p^{-1}+q^{-1/14})
\end{equation}
such that for every $(f,i)\in\mathcal P$,
\begin{equation}\label{cover}
       i+\tau_q\equiv\lambda f\pmod q
                      \qquad\text{for some }\lambda\in\Lambda_q .
\end{equation}
\end{prop}

\begin{proof}
If $q\nmid f$, write $\lambda=(i+\tau_q)/f$ in $\F_q$. Then
$U_j\equiv d(\lambda+s_j)\pmod q$. The ratio $\xi$ of the nonzero roots
of \eqref{frey} and the invariant $j(E_{f,i})$ satisfy
\[
       \xi=-\frac{R}{L}=-\frac{s(\lambda+t)}{(t-s)\lambda},
       \qquad
       j(E_{f,i})=256\,\frac{(1-\xi+\xi^2)^3}{\xi^2(1-\xi)^2}
                  \quad\text{in }\F_q .
\]
The map $\lambda\mapsto\xi$ is injective since $q\nmid st(t-s)$,
and each $j$ gives at most six possible $\xi$. Lemmas~\ref{same} and \ref{trace}
give \eqref{msize} for the set of resulting slopes.
If $q\mid f$, then $f\mid N_i$ gives $i+\tau_q\equiv0\pmod q$,
so every slope works. We may take $\Lambda_q=\{0\}$ if all pairs
are of this kind.
\end{proof}

\section{An inverse sieve for lines}

The planar inverse sieve of Helfgott and Venkatesh
\cite[Theorem~1.1]{HV} concerns sets occupying $O(q)$ residue
classes for every prime $q$. See also Walsh \cite[Theorem~1.1]{Wal}
in higher dimensions. In \eqref{cover} there may be as many as
$q m_q$ classes, with $m_q$ unbounded. What matters here is that
they lie on lines through a common point of the vertical axis.
The point may vary freely with $q$.

\begin{prop}\label{line}
Fix $0<\kappa\le1$ and $B\ge1$. There are effective constants
$\delta_0>0$, $k_1$, $H_0$ and $Z_0$, depending only on $\kappa,B$,
with the following property. Let $k\ge k_1$ and
\[
 \mathcal P\subseteq ([1,k]\times[0,k-1])\cap\Z^2,\qquad
 |\mathcal P|\ge\kappa k,
\]
with at most $B$ points above any first coordinate. Let $\mathcal Q$
be a set of primes up to $k$ such that
$\sum_{q\le k,\,q\notin\mathcal Q}(\log q)/q\le B$.
For each $q\in\mathcal Q$ suppose that $\tau_q\in\F_q$ and
$\varnothing\ne\Lambda_q\subseteq\F_q$ satisfy
\[
 \begin{gathered}
 i+\tau_q\equiv\lambda f\pmod q\quad\text{for some }\lambda\in\Lambda_q
      \quad\text{for every }(f,i)\in\mathcal P,\\
 m_q=|\Lambda_q|,\qquad m_q/q\le B(\delta_0+q^{-1/14}).
 \end{gathered}
\]
Then a line $i=v+\alpha f$, with $v,\alpha\in\Q$, contains at least
$k/H_0$ points of $\mathcal P$. Writing $v=c/D$ in lowest terms with
$D>0$, we have $D\le2H_0$, $|c|\le4H_0k$, and
\begin{equation}\label{intercept}
     v\equiv-\tau_q\pmod q,\qquad \alpha\bmod q\in\Lambda_q
                    \qquad(q\in\mathcal Q,\ q>Z_0).
\end{equation}
Both denominators are prime to every $q$ in \eqref{intercept}.
\end{prop}

\begin{proof}
Set $\eta=10^{-8}$. Initially take $\delta_0\le\eta/(2B)$ and fix
$Q_0=Q_0(B)$ so that
\begin{equation}\label{cap}
                (m_q+1)/q\le\eta\qquad(q\in\mathcal Q,\ q>Q_0).
\end{equation}
We use only \eqref{cap} until the final step. Write
$\omega(\mathcal B)=\sum_{q\in\mathcal B}(\log q)/q$.

We first put $\mathcal P$ on a curve of small degree.
Let $R=\lfloor k^{1/50}\rfloor$ and $N=(R+1)(R+2)/2$.
Evaluate the $N$ monomials $X^aY^b$ of degree at most $R$ at any
$N$ points $(f,i)\in\mathcal P$. The resulting determinant $\Delta$
satisfies $|\Delta|\le N!\,k^{NR}$. For each $q\in\mathcal Q$ with
$k^{1/200}<q\le k^{1/100}$ put
\[
       F_q(X,Y)=\prod_{\lambda\in\Lambda_q}(Y+\tau_q-\lambda X)
\]
using integer lifts. In the column for $X^aY^b$ replace the monomial by
\[
       X^aY^{b-jm_q}F_q^j,\qquad j=\lfloor b/m_q\rfloor .
\]
The change is triangular with diagonal entries one when ordered by
$Y$-degree. Each new column is divisible by $q^j$. If $\Delta\ne0$,
then
\[
 v_q(\Delta)\ge\sum_{b=0}^{R}(R-b+1)\lfloor b/m_q\rfloor
             \ge R^3/(100m_q),
\]
by restricting to $R/3\le b\le R/2$ and using $m_q\le q=o(R)$.
For large $k$ all these primes exceed $Q_0$. Their weight is at least
$(\log k)/400$ by Mertens' estimate \cite{RS} and the bound on the
omitted weight. Consequently
\[
       \frac{R^3\log k}{40000\eta}\le\log|\Delta|\le3R^3\log k,
\]
a contradiction. The evaluation matrix has rank less than $N$, so a
nonzero polynomial of degree at most $R$ vanishes on $\mathcal P$.

We bound the points on an irreducible factor $G$ over $\mathbb C$ of
degree $r\ge2$. If $G$ is not proportional to its conjugate, B\'ezout's
theorem gives at most $r^2$ real points. Otherwise we take $G$ real
and divide the box into squares of side $w=\lceil k^{1/10}\rceil$.
Only $O(rk/w+r^2)$ squares meet the curve. Indeed, each grid line
has at most $r$ intersections. In a square with no boundary intersection
a leftmost point of the curve satisfies $G=G_Y=0$, even if singular.
There are at most $r(r-1)$ such points since $G$ cannot depend on $X$
alone.

Assign boundary points to a single square and mark one point on $G$
in each occupied square. Every other point there differs from the
marked point by a nonzero integer vector of sup norm at most $w$.
For each vector there are at most $r^2$ pairs by B\'ezout applied to
$G$ and its translate. Indeed, proportionality would give equality
of the polynomials by their leading terms, hence invariance along an
entire line by polynomiality. This contradicts irreducibility and
$r\ge2$. Summing over the vectors and then over the factors gives
\[
                 O(Rk/w+R^2w^2)=o(k)
\]
points on the nonlinear components.

Call a line \emph{rich} if it is a component containing at least
$k^{4/5}$ points of $\mathcal P$. The remaining lines contain at most
$Rk^{4/5}=o(k)$ points in all. The rich lines therefore cover at least
$\kappa k/2$ distinct points. Each is nonvertical and contains two
integer points. Write its equation as $i=v+(a/e)f$ with
$e>0$ and $\gcd(a,e)=1$. If it contains at least $k/H$ points,
$H\le2k^{1/5}$, the spacing vector $(e,a)$ gives
\begin{equation}\label{hbound}
        \max(|a|,e)\le2H,\qquad ev=ei-af\in\Z,\qquad |ev|\le4Hk .
\end{equation}

At $q\in\mathcal Q$ with $q\nmid e$ call this line \emph{compatible}
if it satisfies the two congruence conditions in \eqref{intercept}.
Otherwise its first coordinates occupy at most $m_q+1$ classes modulo
$q$. In fact, when $v+\tau_q\ne0$ each $\lambda$ determines at most
one class from $(\lambda-a/e)f=v+\tau_q$. When $v+\tau_q=0$ and
$a/e\notin\Lambda_q$ only $f=0$ is possible modulo $q$.

To estimate the weight of incompatible primes we use Gallagher's
larger sieve \cite{Gal}. If $n_0$ distinct integers in an interval
of length $W\ge2$ occupy at most $r_q$ residue classes at
$q\in\mathcal B$, then
\begin{equation}\label{gall}
             \sum_{q\in\mathcal B}(\log q)(1/r_q-1/n_0)\le\log W .
\end{equation}
Indeed at least $n_0^2/r_q-n_0$ ordered pairs of distinct integers
are congruent modulo $q$ by Cauchy's inequality. Sum with weight
$\log q$ and use the bound $\log W$ on the logarithm of each
absolute difference.

The scale of the interval is crucial. Suppose $H_1\le H\le2k^{1/5}$,
where $H_1=H_1(B)$ is large, and set
\[
                    \mathcal T_H=\mathcal Q\cap(H^{1/4},H^{1/2}].
\]
We have $H^{1/4}>Q_0$ and $\omega(\mathcal T_H)\ge(\log H)/5$.
For a rich line containing at least $k/H$ points, some interval of
length $H^2$ contains $n_0\ge H/2$ of their first coordinates, since
$2k/H^2$ intervals suffice to cover $[1,k]$. Apply \eqref{gall}
to these coordinates and to the incompatible primes
$\mathcal B\subseteq\mathcal T_H$ with $q\nmid e$. By \eqref{cap},
\[
 \omega(\mathcal B)
 \le\eta\left(2\log H+\frac{1}{n_0}\sum_{q\le\sqrt H}\log q\right)
 \le3\eta\log H .
\]
Primes in $\mathcal T_H$ dividing $e$ cost at most
$H^{-1/4}\log(2H)\le(\log H)/100$ by \eqref{hbound}. For any two
such lines, possibly equal, the primes at which both are compatible
therefore have weight at least
\begin{equation}\label{pairweight}
                         (\log H)/8 .
\end{equation}

Taking $H=k^{1/5}$ includes every rich line. Write two intercepts
as $u/e$ and $u'/e'$. Every common compatible prime divides
$ue'-u'e$. If this were nonzero the sum of the logarithms of
these primes would be $O(\log k)$ by \eqref{hbound}, whereas
\eqref{pairweight} gives at least $H^{1/4}(\log H)/8$.
Thus all rich lines have the same intercept.

We now count their distinct slopes. For $H_1\le H\le2k^{1/5}$ let
$J=J(H)$ count rich lines with at least $k/H$ points. For
$q\in\mathcal T_H$ let $n_q$ count the compatible lines among them,
excluding those with $q\mid e$. Summing \eqref{pairweight} over
ordered pairs gives
\[
              \sum_{q\in\mathcal T_H}n_q^2\,\frac{\log q}{q}
                   \ge J^2(\log H)/8.
\]
The $n_q$ slopes occupy at most $m_q$ classes. A coincidence modulo
$q$ of two distinct slopes forces $q\mid ae'-a'e$, with
$0<|ae'-a'e|\le8H^2$. Counting pairs as in \eqref{gall} gives
\[
 \sum_{q\in\mathcal T_H}(\log q)(n_q^2/m_q-n_q)
                           \le J^2\log(8H^2).
\]
By \eqref{cap} and $\sum_{q\le\sqrt H}\log q\le2\sqrt H$,
\[
              \frac{J^2\log H}{8\eta}
                \le J^2\log(8H^2)+2J\sqrt H .
\]
In particular $J(H)\le\sqrt H$.

Choose an integer $H_0\ge H_1$ with $5/\sqrt{H_0}<\kappa/4$, and take
$k\ge H_0^5$. For $H=2^jH_0\le k^{1/5}$, $j\ge0$, the rich lines
with population in $[k/(2H),k/H)$ cover at most
$J(2H)k/H\le\sqrt2\,k/\sqrt H$ points. Summing gives less than
$5k/\sqrt{H_0}$ points. Hence one rich line contains at least
$k/H_0$ points. The bounds for $c,D$ follow from \eqref{hbound}.

Finally impose $\delta_0\le1/(8BH_0)$ and take $Z_0>2H_0$ with
$BZ_0^{-1/14}+Z_0^{-1}\le1/(8H_0)$. At every $q\in\mathcal Q$
above $Z_0$, the slope denominator $e$ and its divisor $D$ are units. Incompatibility would
give at most
\[
          (m_q+1)(k/q+1)\le2k(m_q+1)/q\le k/(2H_0)
\]
points on the line. This proves \eqref{intercept}.
\end{proof}

\section{Proofs of the main theorems}\label{sec:end}

Apply Proposition~\ref{line} to the pairs of Section~\ref{sec:trace}. Lemmas~\ref{groups} and \ref{same} and
\eqref{weight} allow us to fix $\kappa,B$ in terms of $A$ alone,
taking $B$ large enough for \eqref{msize}. Thus $1/p\le\delta_0$
suffices for the slope bound. Write $v=c/D$ for the intercept
and fix an integer $K\ge2$ with $D\le K$ and $|c|\le Kk$.
After increasing $Z_0$ beyond $K$ and $\mathcal D$, we obtain from
\eqref{ad} and \eqref{intercept}
\begin{equation}\label{anchor}
 C=Dn+cd,\qquad
 q\mid C\quad\text{whenever }Z_0<q\le k,\ q\nmid pd .
\end{equation}
We have $C\ne0$, since otherwise $n/d=-c/D$ in lowest terms
would give $d=D$, $n=-c$ and $M\le2Kk$, contrary to \eqref{height}.

For any index $\ell=(c+tz)/D$ we have
\[
                 \frac{N_\ell}{t}=\frac{C}{Dt}+\frac{dz}{D}.
\]
Thus three values of $t$ whose reciprocals are in arithmetic progression
give three distinct values of $N_\ell/t$ in arithmetic progression,
provided $z$ is the same. We shall choose $t$ and $z$ so that these
three quotients have the same smooth part. The construction uses only the intercept, so we are free to choose
the three indices anywhere in $S$.

\begin{lem}\label{shape}
For each sufficiently large fixed integer $Z>\max(Z_0,6K)$ there
is an effective bound $B_0=B_0(A,K,Z)$ such that, for all sufficiently
large $k$, there are pairwise coprime squarefree integers
$1<A_0<A_1<A_2\le B_0$ in arithmetic progression with
\begin{equation}\label{shapeb}
 A_j\equiv1\pmod{D\,Z!},\qquad \gcd(A_j,d)=1,\qquad
 A_2/A_0\le1+1/(100K).
\end{equation}
\end{lem}

\begin{proof}
Put $W=D\,Z!$ and take $A_j=1+W(u+j)$ for integers $U\le u<2U$.
All prime divisors exceed $Z$, and a common prime divisor of two
terms would divide $2W$. For $U\ge2$ the terms are at most $4WU$.
Assume $k\ge4WU$. The number of $u$ excluded by coprimality with
$d$ is at most
\[
  3U\sum_{\substack{Z<q\le4WU\\q\mid d}}\frac1q+3\pi(4WU)
   \le\frac{3U\Omega}{\log Z}+3\pi(4WU).
\]
Square divisors exclude at most
$3U\sum_{q>Z}q^{-2}+3\sqrt{4WU}$ further choices.
By \eqref{dcost} we can first fix $Z$ large enough, then $U\ge200K$
large enough for all $D\le K$, to make the sum of the two bounds
less than $U$. Here we use $\pi(4WU)=o(U)$ for fixed $W$.
Take $B_0=4KZ!\,U$ and note that $A_2/A_0\le1+2/U$.
\end{proof}

Fix $Z$ as in Lemma~\ref{shape} with $3\sum_{q>Z}q^{-2}<1/4$,
and suppose $\min(p,k)>B_0$. Put
\[
       P_*=A_0A_1A_2,\qquad t_j=P_*/A_j,\qquad
       \ell_j=\frac{c+t_j z}{D}\quad(0\le j\le2).
\]
The integers $t_j$ are squarefree, $t_j\equiv1\pmod{D\,Z!}$,
and $1/t_j=A_j/P_*$. In particular,
\begin{equation}\label{shapeind}
             DN_{\ell_j}=C+dt_jz,\qquad
             \frac{N_{\ell_j}}{t_j}=\frac{CA_j}{DP_*}+\frac{dz}{D}
\end{equation}
whenever the indices are integral and in range.

\begin{lem}\label{finalz}
There are integers $z\ne0$ and $F\ge1$ such that
$\ell_j\in S$ and $a_{\ell_j}=t_jF$ for $j=0,1,2$.
\end{lem}

\begin{proof}
Restrict $z$ by $k/3\le(c+t_0z)/D\le2k/3$. This interval has
length $Dk/(3t_0)$ and $|t_0 z|\le2Kk$. By \eqref{shapeb},
$|1-t_j/t_0|\le1/(100K)$, so $|\ell_j-\ell_0|\le k/(50D)$.
All three indices lie in $[0,k-1]$ for large $k$.

Choose an integer $r_0$ with $\gcd(n+dr_0,Z!)=1$ by the Chinese
remainder theorem, using $\gcd(n,d)=1$. Impose
$z\equiv Dr_0-c\pmod{D\,Z!}$. Then all $\ell_j$ are integral and
congruent to $r_0$ modulo $Z!$, including at primes dividing $D$.
No prime up to $Z$ divides $N_{\ell_j}$.

For $q\mid P_*$ we have $Z<q\le B_0<\min(p,k)$ and $q\nmid d$,
so $q\mid C$ by \eqref{anchor}. Exclude $z\equiv0\pmod q$.
This ensures $q\nmid N_{\ell_j}$ for the unique $j$ with $q\nmid t_j$.
For each of the other two indices exclude the class
\[
                    C/q+d(t_j/q)z\equiv0\pmod q.
\]
Since $q\parallel t_j$ in these two cases, we have excluded at most
three classes and ensured $v_q(N_{\ell_j})=v_q(t_j)$ for all $j$.
Fix one allowed class at each $q\mid P_*$. The combined conditions
give a progression of step $D\,Z!\,P_*$ with
\[
              L=\frac{k}{3t_0 Z!P_*}+O(1)\gg_{B_0,Z} k
\]
choices in the interval. In particular $z\ne0$.

For $Z<q\le k$ with $q\nmid dpP_*$ the congruence
$q^2\mid N_{\ell_j}$ removes at most one class of the progression
parameter modulo $q^2$, by \eqref{shapeind}. The total loss is at most
\[
                 3L\sum_{q>Z}q^{-2}+3\pi(k)<L/2 .
\]
If $p\le k$ and $p\nmid d$, we discard at most $3(L/p+1)<L/8$
choices to avoid divisibility by $p$, since $p>163$.
Finally, the maps $z\mapsto\ell_j$ are injective, so the omitted
indices cost at most $3m=o(L)$ choices.

For any surviving choice and any $Z<q\le k$ with $q\nmid dpP_*$,
\eqref{anchor} and \eqref{shapeind} give
$q\mid N_{\ell_j}$ exactly when $q\mid z$. Such a prime occurs
to exponent one, and no prime dividing $d$ occurs. Thus
\[
                F=\prod_{\substack{Z<q\le k,\ q\mid z\\q\nmid dpP_*}}q
\]
works for all three indices.
\end{proof}

\begin{proof}[Proof of Theorem~\ref{smooth}]
For the $z,F$ of Lemma~\ref{finalz} the indices are distinct and $p$ is odd. Hence
\eqref{ai} and \eqref{shapeind} give
\[
    (\eps_{\ell_j}x_{\ell_j})^p
        =\frac{N_{\ell_j}}{F t_j}
        =\frac{CA_j}{DFP_*}+\frac{dz}{DF}\qquad(0\le j\le2).
\]
The common difference is $C(A_1-A_0)/(DFP_*)\ne0$. The three
roots are nonzero and pairwise coprime, contrary to Darmon and Merel
\cite[Main Theorem, part~1]{DM}.

All choices are uniform in $p$. The effective
estimates in Lemma~\ref{log} and the estimates for primes in
\cite{RS} fix $H_*,T,J_*$ and a finite set of possible shifts and
coefficients. Lemmas~\ref{same} and \ref{trace} then give $\kappa,B$
independently of $p$. Proposition~\ref{line} fixes $H_0$ before
$\delta_0$ and $Z_0$. Taking $K=4H_0$, we may now fix $Z$ and $B_0$
uniformly. Choose $p_0$ at least as large as $163$, every possible
$\mathcal D$, $\delta_0^{-1}$ and $B_0$. The contradiction above
excludes $p>p_0$ for sufficiently large $k$, and \eqref{smallp}
bounds $k$ for $p\le p_0$. This proves smoothness with an effective
threshold depending only on $A$.

To bound $M$ and $d$, apply the deletion argument of
\eqref{factorial} to the smooth terms. We can choose
$r=k-m-\pi(k)$ terms whose product divides $(k-1)!$.
Write $w=\min_{0\le i<k}|N_i|$, including omitted positions.
The $j$th smallest absolute value among the chosen terms is at least
$(j-1)d/2$ by spacing, and the smallest is at least one. Hence
\begin{equation}\label{finitebox}
     w^r\le(k-1)!,\qquad (d/2)^{r-1}\le\frac{(k-1)!}{(r-1)!}\le k^{k-r}.
\end{equation}
Since $k-r\ll_A k/\log k$, we obtain $d\ll_A1$ and
$w\le k^{k/r}\ll_A k$. Thus $M\le w+(k-1)d\ll_A k$.
\end{proof}

We record the effect of the common difference on the number of
omissions. Suppose \eqref{prod} holds under the hypotheses of
Theorem~\ref{smooth} with $d\ge3$. Every term of the form $\pm q$
with $q>k$ must be omitted. The parts of $[n,n+(k-1)d]$ outside
$[-k,k]$ have total length at least $(k-1)d-2k$. Reflect the negative
part and count primes in the classes $n$ and $-n$ modulo $d$ on the
respective intervals. Since $M\ll_A k$ and $d\ll_A1$, the prime number
theorem in arithmetic progressions, in the effective form of Bennett,
Martin, O'Bryant and Rechnitzer \cite[Theorem~1.3]{BMOR}, gives
\begin{equation}\label{primecount}
       m\ge\frac{d-2}{\varphi(d)}\,\frac{k}{\log k}
                       -O_A\!\left(\frac{k}{\log^2 k}\right).
\end{equation}
Indeed on either interval $1/\log x=1/\log k+O_A(1/\log^2 k)$.

In particular, let $\mu_h(k)$ be the minimum of $m$ over all
$n,d,S,b,y$ in \eqref{prod} with $d\ge3$ and $b$ $k$-smooth.
Since $(d-2)/\varphi(d)\ge1/2$, taking $A=1$ in \eqref{primecount}
gives the lower bound in
\[
                \mu_h(k)=\frac{k}{2\log k}
                          +O\!\left(\frac{k}{\log^2 k}\right)
                  \qquad(h\ge2).
\]
The lower bound is automatic for $m>k/\log k$. For the upper
bound take $d=3$ and $n=1-3\lfloor k/2\rfloor$. Each exterior
interval has length $k/2+O(1)$. Omit the terms $\pm q$ with $q>k$.
The same prime count gives the stated main term and error.
As $M<2k$ and zero does not occur, all remaining terms are smooth.
Take $b$ equal to their product and $y=1$.

For the complete product, write $P_j=P_j(k)$ for the $j$th prime
strictly greater than $k$. We claim that for sufficiently large $k$,
\eqref{prod} with $m=0$ is soluble in $k$-smooth $b$ and integral $y$
precisely for
\begin{equation}\label{list}
\begin{array}{ll}
 d=1, &1\le n\le P_1-k\quad\text{or}\quad 1-P_1\le n\le-k,\\[2pt]
 d=2, &2-P_1\le n\le P_1-2k,\quad n\text{ odd}.
\end{array}
\end{equation}
Indeed \eqref{primecount} excludes $d\ge3$. After reversing the terms
and changing their signs if necessary, assume that $N_{k-1}=M$.
If $n>k$, then $(n,M]$ contains a prime by \cite[Theorem~1.3]{BMOR}
applied to the class $1$ modulo $3$, since $M-n\ge k-1$ and $M\ll k$.
It is odd and must occur in the progression, a contradiction.
Thus $n\le k$ and every prime in $(k,M]$ occurs. We conclude that
$M<P_1$. For $d=1,2$ this inequality and avoidance of zero give
exactly \eqref{list} in the original orientation. Conversely every
listed progression consists of nonzero smooth terms.

\begin{proof}[Proof of Theorem~\ref{integer}]
Taking $b=1$ gives \eqref{list}. By Bertrand's postulate there is a prime $k/2<q<k$.
It divides one or two terms, each to exponent one since
$q^2>M$. Thus $h=2$. If $d=1$, reflection if needed gives a
product of consecutive positive integers in absolute value,
contrary to Erd\H{o}s and Selfridge \cite{ES}.

Let $d=2$. Since $M<P_1<2k$, the progression has both signs.
Pair opposite terms. The unpaired absolute values are consecutive
odd integers whose product is a square. Three or more are excluded
by Saradha \cite[Corollary~1]{Sar}, and $u(u+2)=(u+1)^2-1$ lies
strictly between consecutive squares for $u\ge1$.

If all terms are paired, then $n=1-k$ and the sign condition gives
$4\mid k$. Otherwise the single unpaired term has absolute value $k$,
so $k$ is an odd square. Since $k\equiv1\pmod4$, an extra negative term would give
$(k+1)/2$ negative terms, an odd number. Thus the unpaired term
is positive and $n=2-k$. Conversely the pairings give positive squares in both
cases.
\end{proof}

Finally, write $x=n/d$ in \eqref{curve} in lowest terms with $d>0$.
The fraction
\[
                    y^h=\frac{\prod_{i=0}^{k-1}N_i}{d^k}
\]
is reduced, so its signed numerator and positive denominator are
integer $h$th powers. Theorem~\ref{integer} leaves only $h=d=2$
for large $k$. The denominator excludes odd $k$, and pairing gives
\eqref{family}. For each remaining length, Bennett and Siksek
\cite[Theorem~1]{BS16} give finiteness of the triples $(h,x,y)$
with $y\ne0$ and $(k,h)\ne(2,2)$. This proves the asserted finiteness
over all lengths.

\clearpage
\appendix
\section{Short progressions}
\begingroup
\linespread{1.00}\selectfont
An index $i$ is \emph{bad} if $N_i=0$ or some prime $q>k$ divides $N_i$.

\begin{prop}\label{small}
Let $u\in\{0,1,2\}$ and suppose there are at most $u$ bad indices.
Put $K_0=8$, $K_1=24$ and $K_2=34$. For $k\ge K_u$ we have
\begin{equation}\label{smallbound}
                 d\le2,\qquad M<P_{u+1}<2k .
\end{equation}
Each $K_u$ is optimal for the conclusion $d\le2$.
If $u=0$ and $k\ge5$, the complete list consists of \eqref{list}
and the following additional pairs.
\[
\begin{array}{c|l}
 k & (n,d)\\ \hline
 5 &(-16,7),\ (-12,7),\ (-8,3),\ (-4,3)\\
 7 &(-10,3),\ (-8,3)
\end{array}
\]
\end{prop}

\begin{proof}
With $r=k-u-\pi(k)\ge2$ and $w=\min_i|N_i|$, the deletion and
spacing arguments give \eqref{finitebox} from any $k-u$ good terms.

Suppose first that $k\ge1024$. By Rosser and Schoenfeld
\cite[(3.6)]{RS}, $\pi(k)<1.26k/\log k$. Using
$\log((k-1)!)\le k\log k-k+1$ in \eqref{finitebox} gives
\begin{align*}
 \log(w/k)&\le
 \frac{0.26+(2\log k+1)/k}{1-1.26/\log k-2/k}<\log 2
                   &&(w>0),\\
 \log(d/2)&\le
 \frac{1.26+2(\log k)/k}{1-1.26/\log k-3/k}<\log(11/2).
\end{align*}
Hence $w<2k$ and $d\le10$.

For $x\ge1024$ every reduced class modulo $3\le d\le10$ contains
a prime in $(x,9x/8]$. For $x\ge8\cdot10^9$ the sum of $\log q$
over these primes is at least
\[
       \frac{x}{8\varphi(d)}-\frac{17x}{8\cdot840\log x}>0
\]
by \cite[Theorem~1.2 and (1.10)--(1.11)]{BMOR}. For each of the $30$ classes
start at $X=1024$ and find the largest prime $Y\le9X/8$ in the class by
trial division. Check $Y>X$, which covers $[X,Y)$, and replace $X$ by $Y$.
Repeating until $X\ge8\cdot10^9$ takes $4115$ steps in all.

The class $1\bmod 3$ suffices for $d=1,2$. Iterating three times
gives three distinct primes in $(x,(9/8)^3x]$ in any required class.
In particular $P_3<2k$. As in the proof of \eqref{list}, assume
$N_{k-1}=M$. If $n>k$, then $n=w<2k$ and $M\ge n+k-1>(9/8)^3n$.
If $n\le k$ and $d\ge3$, then $M\ge3(k-1)/2>(9/8)^3 k$.
In either case three primes greater than $k$ occur in the progression.
Thus $n\le k$ and $d\le2$. Every prime in $(k,M]$ occurs, proving
\eqref{smallbound}.

For $5\le k<1024$ take $r=k-\pi(k)$ if $k<12$ and $r=k-2-\pi(k)$
otherwise. Let $L,D_*$ be the largest $w,d$ allowed by \eqref{finitebox}.
Since $w\le L$, it suffices to test
\[
  1\le d\le D_*,\qquad -L-(k-1)d\le n\le L,\qquad \gcd(n,d)=1.
\]

For $|t|\le L+(k-1)D_*$ put $\chi(t)=1$ if $t=0$ or a prime $q>k$
divides $t$, and $\chi(t)=0$ otherwise. Within each reduced class
modulo $d$ the number $R(n)=\sum_{i=0}^{k-1}\chi(n+id)$ satisfies
\[
                  R(n+d)=R(n)-\chi(n)+\chi(n+kd).
\]
Checking all $19\,168\,739$ triples $(k,n,d)$ gives \eqref{smallbound} for
$R(n)\le u$ and $k\ge K_u$. For $R(n)=0$ the only pairs outside
\eqref{list} are the six listed above \cite[\S1]{P2}.

The following examples show that each $K_u$ is sharp.
\[
\begin{array}{c|r|c|c}
 k&n&d&\text{bad indices}\\ \hline
 7&-10&3&\varnothing\\
 23&-28&3&\{19\}\\
 33&-38&3&\{25,27\}
\end{array}
\qedhere
\]
\end{proof}

Let $I=\{0,\ldots,k-1\}\setminus S$ and suppose $d>2$ and all
retained terms are $k$-smooth. For the choices of $I$ in
\cite[\S1]{P2}, the largest lengths and all extremal pairs are
\[
\begin{array}{c|c|c}
 I& k_{\max} & (n,d)\text{ at }k_{\max}\\ \hline
 \{1\}&19&(-34,3),\ (-26,3)\\
 \{1,2\}&19&(-34,3),\ (-26,3)\\
 \{1,3\}&23&(-40,3),\ (-38,3).
\end{array}
\]
Indeed, Proposition~\ref{small} excludes $k\ge34$. For $19\le k\le33$
the same enumeration applies with $\chi(n+id)=0$ for all $i\notin I$.

\begin{conj}\label{few}
Let $0\le m\le2$ and $k\ge2m+5$. If \eqref{prod} holds with $b$
$k$-smooth, then every retained term is $k$-smooth.
\end{conj}

For $m=0$ this is the smoothness assertion in Pratt's
Conjecture~1.3 \cite{P2}. For squares with positive initial term
and prime power common difference see Laishram and Shorey \cite{LS}
and Laishram, Shorey and Tengely \cite{LST}. The conjecture would
give the same three maxima for \eqref{prod} with the prescribed
omissions. It would also give Theorem~\ref{integer} for every $k\ge5$.
Indeed, the product for each extra pair in Proposition~\ref{small}
has a prime of valuation one. For \eqref{list} the proof of
Theorem~\ref{integer} applies, since $q^2>M$ for $k/2<q<k$,
as one checks directly for $5\le k\le7$. At length four there
are also the cubes $(-6)(-1)(4)(9)=(-9)(-4)(1)(6)=6^3$
in \cite[Conjecture~1.1]{P2}.

Each lower bound is necessary. In the examples below the retained
product is $by^2$ with $b$ $k$-smooth and $y$ divisible by a prime exceeding $k$.
\[
\begin{array}{c|c|r|r|c|r|r}
m&k&n&d&I&b&y\\ \hline
0&4&75&23&\varnothing&864&385\\
1&6&-36&17&\{1\}&34560&7\\
2&8&-125&41&\{2,4\}&-272160000&11
\end{array}
\]
The first two rows use Pratt's examples \cite[\S1]{P2} of lengths seven
(last four terms) and six, respectively. For $m=4$ the bound fails at
$k=2m+5=13$. Take $(n,d)=(-162,41)$ and $I=\{5,8,9,10\}$. Of the retained terms
\[
             -162,\ -121,\ -80,\ -39,\ 2,\ 84,\ 125,\ 289,\ 330
\]
only $289=17^2$ has a prime divisor exceeding $13$. Thus \eqref{prod}
holds with $h=2$, $y=17$ and $b$ $13$-smooth.

We verified Conjecture~\ref{few} for $M\le10^5$ at all lengths and for
$M\le5\cdot10^5$ up to $k=43$. Fix $M\le B$ and a prime $p\mid h$.
Call a nonzero integer $t$ eligible if $p\mid v_q(t)$ for every prime
$q>k$. Each such $q$ divides at most one term, so every retained term
is eligible. A counterexample requires $P_1(k)^p\le B$, bounding both
$k$ and $p$. For fixed $m$ and $P_1(k)$ only the least admissible
length need be tested. Shortening a progression to this length around
a retained nonsmooth term preserves eligibility and requires at most
$m$ omissions.

For each such $k,p$ list the eligible integers in $[-B,B]$.
Reversing and negating the progression if necessary, take the nonsmooth
term $x$ positive. At least one other retained term $x'$ lies within
$m+1$ steps of $x$. For each such pair and $1\le j\le m+1$ keep the
positive integers $d=|x-x'|/j\le2B/(k-1)$ coprime to $x$.
Testing $n=x-id$ for $0\le i<k$ gave more than $m$ ineligible terms
in every case with $M\le B$.

\endgroup

\smallskip
\noindent\textbf{Funding.}
This work was supported by grants 12231009 and 11971224 of the National Natural Science Foundation of China.

\clearpage
\begingroup
\linespread{1.01}\selectfont

\endgroup

\begin{thebibliography}{99}
\setlength{\itemsep}{1.3pt plus .4pt minus .2pt}
\bibitem{BMOR} M.~A.~Bennett, G.~Martin, K.~O'Bryant and A.~Rechnitzer,
\href{https://doi.org/10.1215/ijm/1552442669}{\emph{Explicit bounds for primes
in arithmetic progressions}}, Illinois J. Math. \textbf{62} (2018), 427--532.

\bibitem{BS16} M.~A.~Bennett and S.~Siksek,
\href{https://doi.org/10.1112/S0010437X16007569}{\emph{Rational points on
Erd\H{o}s--Selfridge superelliptic curves}},
Compos. Math. \textbf{152} (2016), 2249--2254.

\bibitem{BS20} M.~A.~Bennett and S.~Siksek,
\href{https://doi.org/10.4007/annals.2020.191.2.2}{\emph{A conjecture
of Erd\H{o}s, supersingular primes and short character sums}},
Ann. of Math. (2) \textbf{191} (2020), 355--392.

\bibitem{Blo} T.~F.~Bloom and O.~Sisask,
\href{https://doi.org/10.2140/ent.2023.2.15}{\emph{The Kelley--Meka bounds for
sets free of three-term arithmetic progressions}},
Essent. Number Theory \textbf{2} (2023), 15--44.

\bibitem{BGP} E.~Bombieri, A.~Granville and J.~Pintz,
\href{https://doi.org/10.1215/S0012-7094-92-06612-9}{\emph{Squares in
arithmetic progressions}}, Duke Math. J. \textbf{66} (1992), 369--385.

\bibitem{BCDT} C.~Breuil, B.~Conrad, F.~Diamond and R.~Taylor,
\href{https://doi.org/10.1090/S0894-0347-01-00370-8}{\emph{On the modularity of
elliptic curves over $\Q$: wild $3$-adic exercises}},
J. Amer. Math. Soc. \textbf{14} (2001), 843--939.

\bibitem{BK} A.~Brumer and K.~Kramer,
\href{https://www.numdam.org/item/CM_1994__92_2_227_0/}{\emph{The conductor of
an abelian variety}}, Compos. Math. \textbf{92} (1994), 227--248.

\bibitem{CH} W.~Castryck and H.~Hubrechts,
\href{https://doi.org/10.1007/s11139-012-9444-0}{\emph{The distribution of the
number of points modulo an integer on elliptic curves over finite fields}},
Ramanujan J. \textbf{30} (2013), 223--242.

\bibitem{DM} H.~Darmon and L.~Merel,
\href{https://doi.org/10.1515/crll.1997.490.81}{\emph{Winding quotients and some
variants of Fermat's Last Theorem}},
J. reine angew. Math. \textbf{490} (1997), 81--100.

\bibitem{DP} P.~Das and K.~Pratt,
\emph{Improved exponent bounds for Erd\H{o}s--Selfridge curves},
preprint, \arxiv{2609.38076} (2026).

\bibitem{DS} F.~Diamond and J.~Shurman,
\href{https://doi.org/10.1007/978-0-387-27226-9}{\emph{A first course in
modular forms}}, Grad. Texts in Math. \textbf{228}, Springer,
New York, 2005.

\bibitem{ES} P.~Erd\H{o}s and J.~L.~Selfridge,
\href{https://doi.org/10.1215/ijm/1256050816}{\emph{The product of consecutive integers is never a power}},
Illinois J. Math. \textbf{19} (1975), 292--301.

\bibitem{Fal} G.~Faltings,
\href{https://doi.org/10.1007/BF01388432}{\emph{Endlichkeitss\"atze f\"ur
abelsche Variet\"aten \"uber Zahlk\"orpern}},
Invent. Math. \textbf{73} (1983), 349--366.
\href{https://doi.org/10.1007/BF01388572}{Erratum},
Invent. Math. \textbf{75} (1984), 381.

\bibitem{Gal} P.~X.~Gallagher,
\href{https://doi.org/10.4064/aa-18-1-77-81}{\emph{A larger sieve}},
Acta Arith. \textbf{18} (1971), 77--81.

\bibitem{HV} H.~A.~Helfgott and A.~Venkatesh,
\href{https://webusers.imj-prg.fr/~harald.helfgott/texts/howsmall.pdf}{\emph{How
small must ill-distributed sets be?}}, in \emph{Analytic number theory.
Essays in honour of Klaus Roth}, Cambridge University Press,
Cambridge, 2009, 224--234.

\bibitem{KM} Z.~Kelley and R.~Meka,
\href{https://doi.org/10.1109/FOCS57990.2023.00059}{\emph{Strong bounds for
3-progressions}}, in \emph{64th IEEE Annual Symposium on Foundations of
Computer Science (FOCS)}, IEEE, 2023, 933--973.

\bibitem{LS} S.~Laishram and T.~N.~Shorey,
\href{https://doi.org/10.4064/aa134-4-1}{\emph{Squares in arithmetic
progression with at most two terms omitted}},
Acta Arith. \textbf{134} (2008), 299--316.

\bibitem{LST} S.~Laishram, T.~N.~Shorey and S.~Tengely,
\href{https://doi.org/10.4064/aa135-2-4}{\emph{Squares in products in
arithmetic progression with at most one term omitted and common
difference a prime power}}, Acta Arith. \textbf{135} (2008), 143--158.

\bibitem{Len} H.~W.~Lenstra, Jr.,
\href{https://doi.org/10.2307/1971363}{\emph{Factoring integers with
elliptic curves}}, Ann. of Math. (2) \textbf{126} (1987), 649--673.

\bibitem{Mazur} B.~Mazur,
\href{https://doi.org/10.1007/BF01390348}{\emph{Rational isogenies of prime degree}},
Invent. Math. \textbf{44} (1978), 129--162.

\bibitem{P1} K.~Pratt,
\href{https://doi.org/10.1112/plms.70237}{\emph{Nontrivial rational points on
Erd\H{o}s--Selfridge curves}},
Proc. Lond. Math. Soc. (3) \textbf{133} (2026), e70237.

\bibitem{P2} K.~Pratt, \emph{Perfect powers with small exponents from products
of terms in progression}, preprint, \arxiv{2611.33008} (2026).

\bibitem{Rem} G.~R\'emond,
\href{https://doi.org/10.5802/jtnb.759}{\emph{Borne polynomiale pour le
nombre de points rationnels des courbes}},
J. Th\'eor. Nombres Bordeaux \textbf{23} (2011), 251--255.

\bibitem{Rib} K.~A.~Ribet,
\href{https://math.berkeley.edu/~ribet/Articles/invent_100.pdf}{\emph{On modular
representations of $\operatorname{Gal}(\overline{\Q}/\Q)$ arising from
modular forms}}, Invent. Math. \textbf{100} (1990), 431--476.

\bibitem{RS} J.~B.~Rosser and L.~Schoenfeld,
\href{https://doi.org/10.1215/ijm/1255631807}{\emph{Approximate formulas
for some functions of prime numbers}},
Illinois J. Math. \textbf{6} (1962), 64--94.

\bibitem{Sand} J.~W.~Sander,
\href{https://doi.org/10.1112/S0024610799007231}{\emph{Rational points on a
class of superelliptic curves}},
J. Lond. Math. Soc. (2) \textbf{59} (1999), 422--434.

\bibitem{Sar} N.~Saradha,
\href{https://doi.org/10.4064/aa-82-2-147-172}{\emph{On perfect powers in
products with terms from arithmetic progressions}},
Acta Arith. \textbf{82} (1997), 147--172.

\bibitem{Wal} M.~N.~Walsh,
\href{https://doi.org/10.1215/00127094-1645788}{\emph{The inverse sieve
problem in high dimensions}}, Duke Math. J. \textbf{161} (2012), 2001--2022.

\end{thebibliography}
\end{document}